\documentclass{article}

\usepackage[margin=1in]{geometry}
\usepackage{amsmath,amsthm,amssymb}
\usepackage{graphicx}
\usepackage{epstopdf}
\usepackage[caption=false]{subfig}
\usepackage{color}
\usepackage[numbers,sort&compress]{natbib}
\usepackage[hidelinks]{hyperref}
\usepackage{booktabs}

\newcommand{\tbl}[2]{%
    \centering
    \caption{#1}
    #2
}

\bibpunct[, ]{[}{]}{,}{n}{,}{,}

\theoremstyle{plain}
\newtheorem{theorem}{Theorem}[section]
\newtheorem{lemma}[theorem]{Lemma}

\newtheorem{proposition}[theorem]{Proposition}

\theoremstyle{definition}

\theoremstyle{remark}
\newtheorem{remark}{Remark}

\title{\textbf{Combustion Fronts in a Competitive 
Exothermic Reaction System}}

\author{Anna Ghazaryan%
\thanks{CONTACT A.~Ghazaryan. Email: ghazarar@miamioh.edu}\\[6pt]
\small Department of Mathematics, Miami University,\\
\small Oxford, OH 45056, USA}

\date{\today}

\begin{document}

\maketitle

\begin{abstract}
We establish the existence of   combustion fronts for a 
reaction-diffusion system that describes  two competitive 
exothermic reactions. The analysis focuses on the regime 
of the  large Lewis number and nearly equal heat releases
of the two reactions. When reactant diffusion is ignored  
and the heat releases coincide, a first integral reduces 
the traveling-wave equations to a planar system. We prove 
the existence of a front with a uniquely determined wave 
speed in this case. Using geometric singular perturbation 
theory, we show that the front persists for small positive 
reactant diffusion. We then allow a small difference in 
heat releases and use matching conditions at the ignition 
threshold and the implicit function theorem to establish 
a locally unique  translationally invariant family of 
traveling fronts. Both the wave speed and the  temperature 
at the burned equilibrium depend smoothly on the 
perturbation parameters.
\end{abstract}

\section{Introduction}

We consider the following system of reaction-diffusion equations that describes combustion with two competitive exothermic reactions, formulated and studied numerically in [2]:
\begin{equation}\label{eq:1}
\begin{aligned}
u_t &= u_{xx}+v\widetilde F(u),\\
v_t &= \frac{1}{\mathrm{Le}}v_{xx}-\beta vF(u).
\end{aligned}
\end{equation}
Here \(u\) denotes temperature and \(v\) is the concentration of unburned reactant. The reaction functions \(\widetilde F\) and \(F\) are given by
\begin{equation}\label{eq:2}
\widetilde F(u)=
\begin{cases}
e^{-1/u}+qre^{-f/u},&u>u_i,\\
0,&u\le u_i,
\end{cases}
\qquad
F(u)=
\begin{cases}
e^{-1/u}+re^{-f/u},&u>u_i,\\
0,&u\le u_i.
\end{cases}
\end{equation}
The system \eqref{eq:1} describes a one-dimensional adiabatic 
combustion process in which a single fuel species is consumed by 
two competing exothermic reactions proceeding in parallel:
$A \longrightarrow B$,  $A \longrightarrow C$.
Each reaction follows Arrhenius kinetics with an ignition cut-off: 
no reaction occurs below the threshold temperature $u_i$. The 
parameter $q > 0$ measures the relative heat release of the two 
reactions, $r > 0$ their relative pre-exponential factors, and 
$f > 0$ the ratio of their activation energies; the case $q = 1$ 
corresponds to two reactions with identical exothermicity. The dimensionless parameter \(\beta>0\) characterizes the exothermicity of the process and is inversely proportional to the reference heat release in the chosen scaling. The Lewis number $\mathrm{Le}$ captures the competition 
between thermal and mass diffusion: values of order 1  are 
characteristic of gaseous fuels, while $\mathrm{Le} \gg 1$ 
corresponds to the solid fuel regime, in which heat diffuses 
much faster than the reactant.  Such models are relevant to solid-fuel combustion and self-propagating high-temperature synthesis of advanced materials.



In the original formulation of \cite{Huang2018}, the ignition temperature   was identified with the ambient temperature  \(u_a\). Here we modify the model by assuming that ignition occurs at a strictly higher temperature, 
$0\le u_a<u_i$,
so that the reaction terms vanish in a neighborhood of the ambient state. This assumption places the unburned equilibrium strictly inside the nonreactive region, allowing us to match the reactive traveling-wave solution to an explicitly determined solution in the nonreactive region. The reaction functions in \eqref{eq:2} retain a jump discontinuity at \(u=u_i\), which will be taken into account in the existence analysis.

The system \eqref{eq:1}  was investigated numerically in \cite{Huang2018} using shooting-relaxation methods for the existence of combustion fronts and the Evans function technique for their stability. It was found that in the different parameter regimes, the dependence of the wave speed on the exothermicity parameter \(\beta\) can be either a single-valued monotone function or a triple-valued S-shaped curve. In the latter case, three traveling-wave solutions coexist for certain parameter values, corresponding to fast, intermediate, and slow branches. The intermediate branch is unstable, while the stability of the fast and slow branches depends on the parameters. In particular, Hopf bifurcations can lead to the loss of stability of steady combustion waves and the emergence of pulsating solutions, including period-doubling behavior. These results demonstrate the rich dynamics of the model, but the existence of traveling fronts in \cite{Huang2018} was established numerically rather than analytically. The multiplicity arises when the heat releases differ
significantly and the Lewis number is of order one; when $q$ is close to $1$
and $\mathrm{Le}\gg 1$, the speed curve is monotone, consistent with the
local uniqueness established in the present work.

The case of a single Arrhenius reaction, particularly with \(u_a=0\), has been studied extensively; see \cite{Balasuriya2007}, \cite{GhazaryanJones2009}, \cite{GhazaryanJones2012}--\cite{Ghazaryan2013} and the references therein. The present work extends this line of investigation to a model with two competitive exothermic reactions and nearly equal exothermicities, with the  emphasis on the existence of traveling fronts.

The paper's objective is to provide a rigorous analytical existence result for traveling combustion fronts in the parameter regime where the two exothermicity parameters are close, 
$
q=1+\delta$, $ |\delta|\ll1
$,
so that the reaction terms differ by a small perturbation. We denote 
\[
E(u)=
\begin{cases}
e^{-f/u},&u>u_i,\\
0,&u\le u_i,
\end{cases}
\]
then
$
\widetilde F(u)=F(u)+\delta rE(u)$.
Consequently, system \eqref{eq:1} takes the form
\begin{equation}\label{eq:4}
\begin{aligned}
u_t&=u_{xx}+vF(u)+\delta rvE(u),\\
v_t&=\varepsilon v_{xx}-\beta vF(u),
\end{aligned}
\end{equation}
where $\varepsilon=1/\mathrm{Le}$.
We seek traveling fronts in the form $(u(x,t),v(x,t))=(u(z),v(z))$, $z=x-ct$,
with wave speed $c>0$. For an accessible introduction to the  traveling waves, we refer the reader to \cite{GLM}. The corresponding traveling-wave equations are
\begin{equation}\label{eq:5}
\begin{aligned}
0&=u_{zz}+cu_z+vF(u)+\delta rvE(u),\\
0&=\varepsilon v_{zz}+cv_z-\beta vF(u).
\end{aligned}
\end{equation}
We impose the boundary conditions
\begin{equation}\label{eq:6}
(u,v)(-\infty)=(u_e,0),\qquad
(u,v)(+\infty)=(u_a,1),
\end{equation}
where \(u_e>u_i\)  is the  temperature of the burned state, which is not prescribed in advance but is determined as part of the solution. Thus, the traveling front connects a burned state, where the reactant has been completely consumed, to the unburned state at ambient temperature.

Since \(u_a<u_i\), the unburned state \((u_a,1)\) is an equilibrium of the system. Mathematically, along the traveling front, the temperature  of the burned state decreases through the ignition threshold \(u_i\). Beyond this point, the reaction terms vanish, and the traveling-wave equations become linear. This structure permits a construction in which the orbit in the reactive region is matched to an explicitly determined solution in the nonreactive region.

When \(\delta=0\), the two reaction terms have equal exothermicities, and the traveling-wave equations admit a first integral. In particular, the boundary conditions imply
$
u_e=u_a+\beta^{-1}.
$
For \(\delta\ne0\), this conserved quantity is no longer available, and the burned temperature generally depends on the perturbation. We therefore treat both the burned temperature and the wave speed as unknowns in the existence problem.

Our analysis focuses on the high Lewis number regime, \(\varepsilon\ll1\). We first consider the limiting problem \(\varepsilon=\delta=0\), for which the traveling-wave equations can be reduced to a planar dynamical system. We then investigate the persistence of traveling fronts under small perturbations in \(\varepsilon\) and \(\delta\), using geometric singular perturbation theory and invariant manifold methods \cite{Jones1995, Fenichel1979}.

The discontinuity of the reaction functions at the ignition temperature requires some care. We apply Fenichel's invariant manifold theory in the reactive region, where the vector field is smooth, and use the explicit linear dynamics in the nonreactive region to match the corresponding trajectories. This approach is motivated by the geometric methods developed for combustion fronts in \cite{GGJ}, \cite{HeatLoss}, and \cite{PMC}, where similar issues arising from ignition cutoffs are addressed.

Our main result, Theorem~\ref{thm:main}, establishes the existence of a locally unique family of traveling  fronts for sufficiently large Lewis numbers and nearly equal heat releases, provided \(\beta(u_i-u_a)<1\). Both the wave speed and the burned temperature depend smoothly on the perturbation parameters. In particular, an integral identity shows that the burned temperature increases with the relative heat release of the second reaction. The proof combines geometric singular perturbation theory with explicit matching in the nonreactive region and an application of the implicit function theorem. 

\section{Existence of Fronts}

\subsection{Reduction and proof strategy}
Setting $\delta = 0$ in system \eqref{eq:5} gives the intermediate system
\begin{equation}\label{eq:7}
  \begin{split}
  0 &= u_{zz} + cu_z + vF(u), \\
  0 &= \varepsilon v_{zz} + cv_z - \beta vF(u).
  \end{split}
\end{equation}
Taking $\varepsilon \to 0$ in \eqref{eq:7} gives the reduced system
\begin{equation}\label{eq:8}
  \begin{split}
  0 &= u_{zz} + cu_z + vF(u), \\
  0 &= cv_z - \beta vF(u).
  \end{split}
\end{equation}
We first establish the existence of traveling fronts for the reduced system \eqref{eq:8}. We then use geometric singular perturbation theory \cite{Jones1995}, based on Fenichel's invariant manifold theory \cite{Fenichel1979}, to extend these solutions to system \eqref{eq:7} for sufficiently small \(\varepsilon>0\). Finally, we investigate their persistence in the full traveling-wave system \eqref{eq:5} for small \(\delta\).

\subsection{The reduced system 
$(\varepsilon=\delta=0)$
}

The system \eqref{eq:8} admits a  first integral. Indeed, multiplying the
second equation by $1/\beta$ and adding to the first gives
$
  \left(u_z + cu + c\beta^{-1}v\right)_z = 0,
$
which holds in both the reactive region $\{u > u_i\}$   and the
nonreactive region $\{u \le u_i\}$, where $F = 0$. Applying the left boundary
condition $(u,v) \to (u_e, 0)$ with $u_z \to 0$ as $z \to -\infty$ gives
\begin{equation}\label{eq:9}
  u_z + cu + c\beta^{-1}v = cu_e.
\end{equation}
Applying also the right boundary condition $(u,v) \to (u_a, 1)$ with
$u_z \to 0$ as $z \to +\infty$ determines the burned temperature:
\begin{equation}\label{eq:10}
  u_e = u_a +\beta^{-1}.
\end{equation}
Thus, when $\varepsilon=\delta=0$,  $u_e$ is not a free parameter but is selected by the boundary conditions;
only the wave speed $c$ remains to be determined.

Since  \(u_e>u_i\),  we must assume
\begin{equation}\beta(u_i-u_a)<1.\label{cond}
\end{equation}
Using \eqref{eq:9}, the first equation of \eqref{eq:8} reduces to the planar system
\begin{equation}\label{eq:11}
  \begin{split}
  u_z &= -cu - c \beta^{-1}v + cu_e, \\
  v_z &= \beta c^{-1}vF(u).
  \end{split}
\end{equation}
Rescaling $\xi = cz$ in \eqref{eq:11}, we obtain 
\begin{equation}\label{eq:12}
  \begin{split}
  u_{\xi} &= -u - \beta^{-1} v + u_e, \\
  v_{\xi} &= \beta c^{-2}vF(u).
  \end{split}
\end{equation}

\begin{figure}[tp]
  \centering
\includegraphics[width=2.8in]{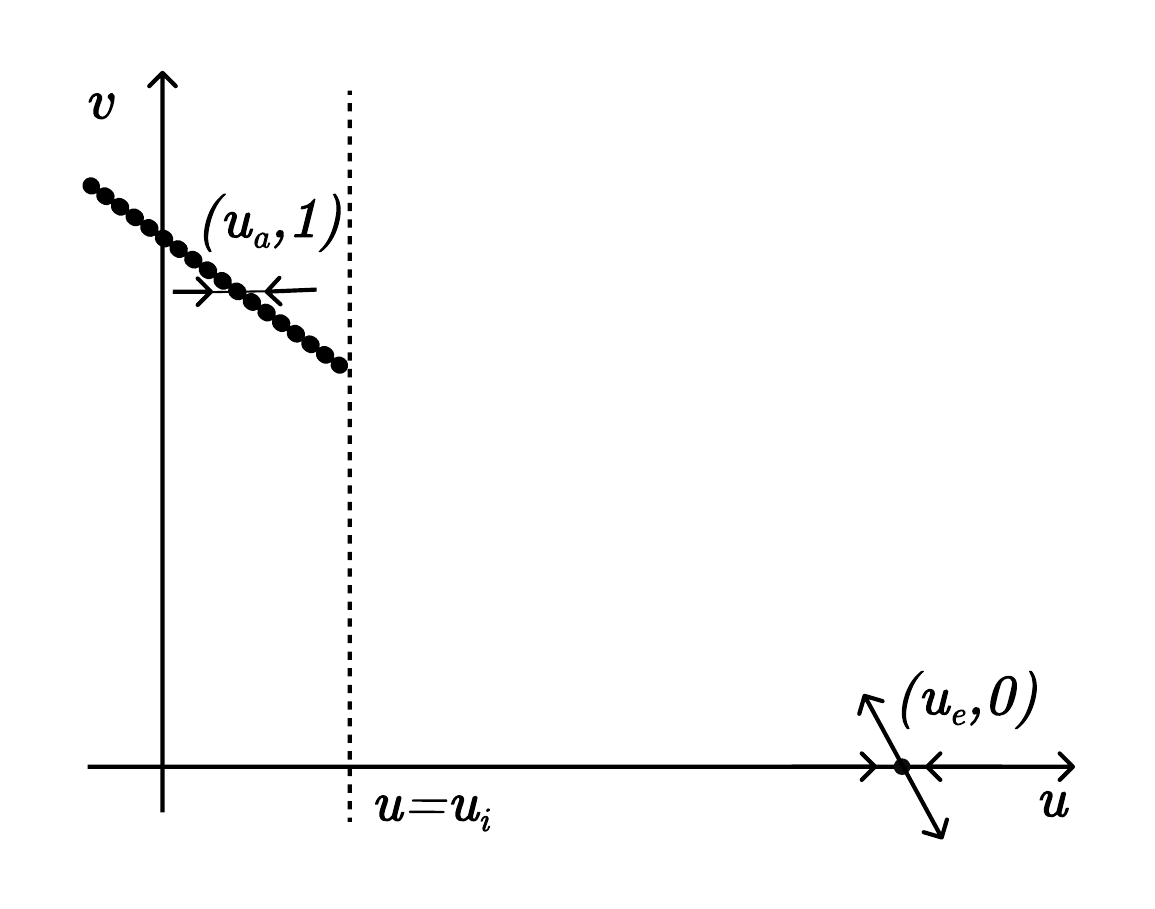}
  \caption{Equilibria of the system \eqref{eq:12} and their stable and unstable eigendirections.}
\label{fig:equilibrium}
\end{figure}

The equilibria of \eqref{eq:12} are the isolated saddle $(u_e, 0)$ in the
reactive region, and the half-line of equilibria
$
  L = \left\{(u,v) : u \le u_i,\; v = \beta(u_e - u)\right\}
$
in the nonreactive region. See Figure~\ref{fig:equilibrium} for illustration.  Clearly, negative values of $u$ are not physically meaningful. 
Note that  $(u_a, 1)$
lies on $L$  due to relation \eqref{eq:10}. 

The linearization of \eqref{eq:12} 
at $(u_e, 0)$ is
\begin{equation*}
  \begin{split}
  \tilde u_{\xi} &= -\tilde  u - \beta^{-1}\tilde  v, \\
 \tilde  v_{\xi} &= \beta c^{-2}F(u_e)\tilde  v,
  \end{split}
\end{equation*}
where $\tilde  u=u-u_e$, $\tilde  v=v$. It has  eigenvalues  $\beta c^{-2}F(u_e)$, where $F(u_e)  > 0$, and $-1$. The eigendirection corresponding to the positive eigenvalue is
\begin{equation}\label{eq:14}
  \left(-\beta^{-1},\; 1 + \beta c^{-2}F(u_e)\right)^T.
\end{equation}
Hence $(u_e,0)$ is a saddle, and its one-dimensional unstable manifold
$W^u(u_e,0)$ leaves $(u_e,0)$ in the direction \eqref{eq:14} into the
region $\{v > 0,\, u < u_e\}$.
As $c$ increases from $0$ to $+\infty$ this eigenvector rotates monotonically
counter-clockwise.

On the other hand, the linearization of \eqref{eq:12} at any point of $L$ with $u<u_i$   (the vector field is discontinuous at \(u_i\))
has a $0$ eigenvalue that corresponds to $L$  and eigenvalue $-1$ with a horizontal eigenvector. The
central-stable manifold $W^{cs}(L)$ is two-dimensional.

Setting $\sigma = c^{-2}$, system \eqref{eq:12} becomes
\begin{equation}\label{eq:15}
  \begin{split}
  u_{\xi} &= -u - \beta^{-1}v + u_e, \\
  v_{\xi} &= \sigma\beta vF(u).
  \end{split}
\end{equation}

For each \(\sigma>0\), consider the positive branch of the unstable manifold \(W^u(u_e,0)\) of \eqref{eq:15}. Along this branch, \(v>0\) and \(u_\xi<0\) in the reactive region \(\{u_i<u<u_e\}\). Indeed, the temperature equation in \eqref{eq:8}, after rescaling, takes the form
\[
u_{\xi\xi}+u_\xi=-\sigma vF(u).
\]
Integrating this equation along the unstable manifold, using \(u_\xi(-\infty)=0\), gives
\begin{equation}
u_\xi(\xi)
=-\sigma\int_{-\infty}^{\xi}
e^{-(\xi-s)}v(s)F(u(s))\,ds<0.
\label{eq:negder}\end{equation}
In particular, the unstable manifold lies in the region $v>\beta(u_e-u)$.

Since \(F\) has a positive lower bound $m$ in the reactive region, the orbit reaches \(u=u_i\) in finite time, and the crossing is transverse. Indeed, if the orbit remained in the reactive region for all \(\xi\), then \(v_\xi\geq\sigma\beta mv\) would imply \(v(\xi)\to+\infty\). Consequently, \(u_\xi=u_e-u-\beta^{-1}v\) would become arbitrarily negative, forcing the orbit to cross \(u=u_i\) in finite time.
 Let $\mathcal{V}(\sigma)$ be the $v$-coordinate of this crossing. As $u$ is
strictly decreasing, we can use $u$ as the independent variable along
the reactive part of the orbit, without introducing any new phase
variables:
\begin{equation}\label{eq:19}
  \frac{dv}{du}=\frac{\sigma\beta vF(u)}{u_e-u-\beta^{-1}v}<0,
  \qquad u_i<u<u_e.
\end{equation}
The denominator is negative along the orbit. We will show that the crossing value \(\mathcal{V}(\sigma)\) is strictly increasing in \(\sigma\).

To establish the nondegeneracy condition needed for the implicit function theorem,
we write $v=v(u;\sigma)$ and $p=\partial_\sigma v(u;\sigma)$. Differentiating
\eqref{eq:19} with respect to $\sigma$ yields
\begin{equation}\label{eq:variational}
\frac{dp}{du}=
\frac{\sigma\beta F(u)(u_e-u)}{(u_e-u-\beta^{-1}v)^2}\,p
+\frac{\beta vF(u)}{u_e-u-\beta^{-1}v}.
\end{equation}
Close to the burned equilibrium, the unstable eigenvector \eqref{eq:14}
gives
\[
 v(u;\sigma)=\beta\bigl(1+\sigma\beta F(u_e)\bigr)(u_e-u)
                  +o(u_e-u).
\]
By smooth dependence of the local graph that corresponds to the unstable manifold on \((u,\sigma)\), differentiating its slope at \(u=u_e\) with respect to \(\sigma\)  we obtain
\[
p(u;\sigma)=\beta^2F(u_e)(u_e-u)+o(u_e-u).
\]
Hence \(p(u;\sigma)>0\) for \(u<u_e\) sufficiently close to \(u_e\).
In \eqref{eq:variational}, the coefficient of $p$ is positive and the
inhomogeneous term is negative. 
For \(p'=Ap+B\) and \(u<u_0\), reversing the integration limits gives
\[
p(u)=e^{-\int_u^{u_0} A(t)\,dt}\,p(u_0)
+\int_u^{u_0}e^{-\int_u^s A(t)\,dt}\,[-B(s)]\,ds.
\]
We use this formula   on  \eqref{eq:variational} and note that   since \(p(u_0)>0\) and \(B<0\), it implies that
\begin{equation}\label{eq:monotone}
\mathcal{V}'(\sigma)=p(u_i;\sigma)>0.
\end{equation}

We next establish the limiting values of $\mathcal{V}(\sigma)$. 

Set \(\Delta=u_e-u_i>0\), and let \(m\) and \(M\) denote the minimum and maximum of the reactive expression \(F_+(u)=e^{-1/u}+re^{-f/u}\) on \([u_i,u_e]\). 

Because $v$ is increasing, the integral representation
\eqref{eq:negder} implies $-u_\xi\le \sigma M v$.
At the ignition crossing, from the first equation of \eqref{eq:15} we have
\[
  -u_\xi^*=\beta^{-1} \mathcal{V}(\sigma)-\Delta>0.
\]
Consequently, for $\sigma\beta M<1$,
\begin{equation*}
  \beta \Delta<\mathcal{V}(\sigma)\le\frac{\beta \Delta}{1-\sigma\beta M}.
\end{equation*}
It follows that
$
  \lim_{\sigma\to0^+}\mathcal{V}(\sigma)=\beta(u_e-u_i)
       =1-\beta(u_i-u_a)<1$,
where we used \eqref{eq:10}. On the other hand, since
$0<-u_\xi=v/\beta-(u_e-u)<v/\beta$, equation \eqref{eq:19}
implies
\[
  \frac{dv}{du}\le-\sigma\beta^2m.
\]
Integrating from $u_e$ to $u_i$ gives
$
  \mathcal{V}(\sigma)\ge\sigma\beta^2m(u_e-u_i)
$, 
so $\mathcal{V}(\sigma)\to+\infty$ as $\sigma\to+\infty$.

Since $\mathcal{V}$ is continuous and strictly increasing from a limit below
$1$ to $+\infty$, there is a unique $\sigma_0>0$, or equivalently
$c_0=\sigma_0^{-1/2}>0$, for which $\mathcal{V}(\sigma_0)=1$. Moreover,
\eqref{eq:monotone} gives the required nondegeneracy
$\mathcal{V}'(\sigma_0)>0$.

For this value of $c_0$, the orbit $W^u(u_e,0)$ crosses $u = u_i$ at the
point $(u_i, 1)$. Since $(u_i, 1)$ lies in the nonreactive region
$\{u \le u_i\}$, the orbit subsequently follows the linear flow of
\eqref{eq:12} with $F = 0$, governed by $u_\xi = -(u - u_e) - \beta^{-1}v$
and $v_\xi = 0$. Hence $v \equiv 1$ for all $z$ past the crossing, and $u$
relaxes exponentially to $u_e - \beta^{-1} = u_a$. The orbit therefore
approaches $(u_a, 1)$ as $z \to +\infty$, which is precisely the target
equilibrium on $L$. 
The resulting traveling-wave profile is continuous and piecewise smooth, satisfying the reduced equations away from the ignition threshold. 

We proved the following lemma. 
\begin{lemma}\label{lem:1}Assume that \eqref{cond} holds.
There exists a unique wave speed $c_0 = c_0(\beta, u_a, u_i, r, f) > 0$ such
that the reduced system \eqref{eq:8} with boundary conditions \eqref{eq:6}
has a heteroclinic orbit with burned temperature $u_e = u_a + \beta^{-1}$.
This solution connects the saddle $(u_e, 0)$ to the equilibrium $(u_a, 1)$
on $L$, crossing the ignition threshold $u = u_i$ transversally with $v = 1$
and $u_z < 0$.
\end{lemma}

\begin{remark}
The transversality of the crossing  of $W^u(u_e,0) $ and $ \{u = u_i\}$,
together with  $\mathcal{V}'(\sigma_0)>0$ in
\eqref{eq:monotone}, provides the nondegeneracy needed for the implicit
function theorem in the subsequent perturbation steps in $\varepsilon$
and $\delta$.
\end{remark}

\begin{figure}[htbp]
  \centering
  \includegraphics[width=0.575\textwidth]{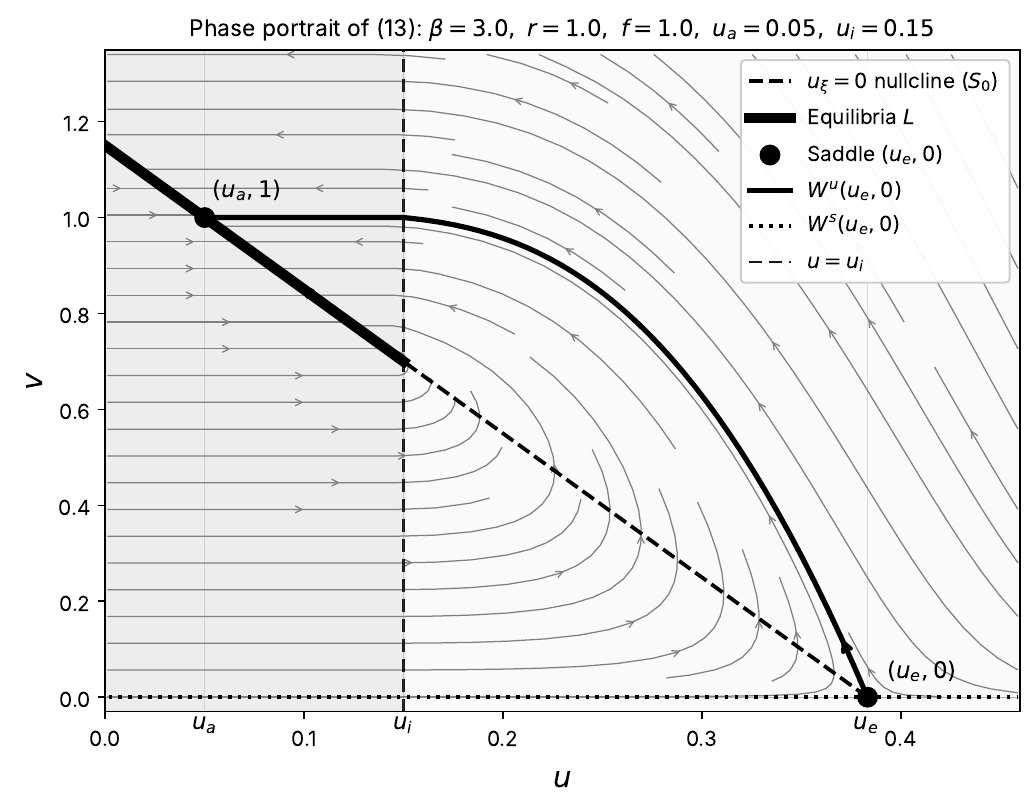}
  \caption{Phase portrait of the reduced system \eqref{eq:15} for
  $\beta=3$, $r=f=1$, $u_a=0.05$, $u_i=0.15$, and $\sigma \approx 5.097$, corresponding to wave speed $c_0 = \sigma_0^{-1/2} \approx 0.443$.
}  \label{fig:phase_portrait1}
\end{figure}

\begin{figure}[htbp]
  \centering
\includegraphics[width=0.575\textwidth]{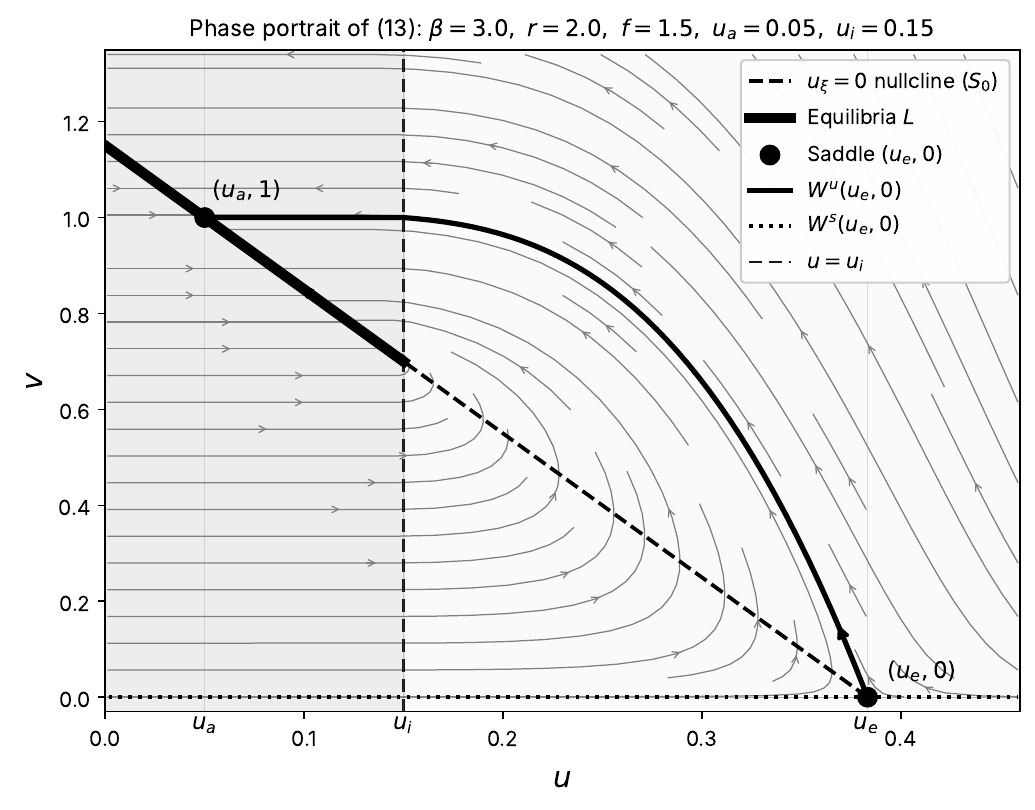}
  \caption{Phase portrait of the reduced system \eqref{eq:15} for
  $\beta=3$, $r=2$, $f=1.5$, $u_a=0.05$, $u_i=0.15$, and
 $\sigma \approx 7.519$, corresponding to wave speed $c_0 = \sigma_0^{-1/2} \approx 0.365$.} 
\label{fig:phase_portrait2}
\end{figure}

The orbits are illustrated in Figures~\ref{fig:phase_portrait1} and \ref{fig:phase_portrait2} for two sets of parameters. The normalized vector field is shown in the background in each figure.

\subsection{The intermediate
system 
$(\varepsilon>0,\ \delta=0)$
}\label{S:23}

We now extend Lemma~\ref{lem:1} to the intermediate system \eqref{eq:7},
which includes the diffusion term $\varepsilon v_{zz}$ with $\varepsilon > 0$
sufficiently small and $\delta = 0$. Adding $\beta^{-1}$ times the second equation of
\eqref{eq:7} to the first  and integrating with  the 
 boundary condition $(u,v,v_z)\to(u_e,0,0)$ as $z\to-\infty$ gives
the conserved quantity
\begin{equation}\label{eq:cons-eps}
  u_z + cu + \varepsilon \beta^{-1}v_z + c\beta^{-1}v = cu_e.
\end{equation}
Applying also the right boundary condition $(u,v,v_z)\to(u_a,1,0)$ as
$z\to+\infty$ again gives $u_e = u_a + \beta^{-1}$, so \eqref{eq:10}
continues to hold.

Introducing $V = v_\xi$ and using \eqref{eq:cons-eps} to substitute for
$u_\xi$ in the rescaled variable $\xi = cz$, system \eqref{eq:7} becomes
the three-dimensional first-order system
\begin{equation}\label{eq:3d}
  \begin{split}
  u_\xi &= u_e - u - \beta^{-1}v - \varepsilon \beta^{-1}V, \\
  v_\xi &= V, \\
  \varepsilon V_\xi &= -V + \beta c^{-2}vF(u).
  \end{split}
\end{equation}
The equilibria of \eqref{eq:3d} include the saddle $(u_e, 0, 0)$ in the
reactive region and the line of equilibria
$
  \mathcal L = \{(u,v,V) : u \le u_i,\; v = \beta(u_e-u),\; V = 0\},
$
in the nonreactive region. The target state $(u_a, 1, 0)$ lies on $\mathcal L$
by \eqref{eq:10}.

We now focus on the orbit in the reactive region.
In the limit $\varepsilon \to 0$, the system  \eqref{eq:3d} becomes
\begin{equation}\label{eq:3d0}
  \begin{split}
  u_\xi &= u_e - u - \beta^{-1}v, \\
  v_\xi &= V, \\
 0&= -V + \beta c^{-2}vF(u).
  \end{split}
\end{equation}
The third equation in \eqref{eq:3d0} determines the two-dimensional slow manifold
\begin{equation}\label{eq:slowmfld}
  M_0 = \left\{(u, v, V) : V = \beta c^{-2}vF(u)\right\}.
\end{equation}
On $M_0$, the flow is described  by replacing $V$ in the second equation by $V = \beta c^{-2} vF(u)$ in \eqref{eq:3d0}, thus, recovering 
 the reduced system \eqref{eq:15}. To verify normal hyperbolicity, we rescale the system 
by $s = \xi/\varepsilon$. The resulting fast system,
\begin{equation}\label{eq:3d0fast}
  \begin{split}
  u_s &= \varepsilon(u_e - u - \beta^{-1}v), \\
  v_s &= \varepsilon V, \\
 V_s&= -V + \beta c^{-2}vF(u),
  \end{split}
\end{equation}
when $\varepsilon=0$, reads 
\begin{equation}\label{eq:3d0fast0}
  u_s = 0, \quad
  v_s = 0, \quad
 V_s= -V + \beta c^{-2}vF(u).
\end{equation}
Its  linearization of \eqref{eq:3d0fast0} at any point of $M_0$ has  two zero eigenvalues that correspond to $M_0$ and a negative  eigenvalue $-1$ that corresponds to a transversal to $M_0$ direction. Hence
$M_0$ is normally attracting.

Since \(F\) is discontinuous at \(u=u_i\), we extend the reactive expression \(F_+(u)=e^{-1/u}+re^{-f/u}\) smoothly to a neighborhood of \(u_i\). We apply Fenichel's theorem to the resulting smooth system on a compact portion of \(M_0\) that contains the relevant reduced orbit and extends across the section \(u=u_i\). For sufficiently small \(\varepsilon>0\), this portion perturbs to a locally invariant slow manifold \(M_\varepsilon\), and the reduced flow on \(M_\varepsilon\) is an \(O(\varepsilon)\) perturbation of the flow on \(M_0\). Since the reduced orbit crosses \(u=u_i\) transversely, the perturbed orbit also crosses this section transversely, with crossing values depending smoothly on \((\sigma,\varepsilon)\).

At \((u_e,0,0)\), the eigenvalues  of the linearization of  the system \eqref{eq:3d0fast} are $-1$ and
$$
\lambda_\pm(\varepsilon)
=
\left(-1\pm\sqrt{1+4\varepsilon\sigma\beta F(u_e)}\right)/(2\varepsilon),
$$
where $\lambda_+(\varepsilon)>0$ and $\lambda_-(\varepsilon)<0$, so \((u_e,0,0)\) is a saddle. 

The locally invariant slow manifold 
\(M_\varepsilon\) contains the equilibrium \((u_e,0,0)\) since it is the only equilibrium  $\varepsilon$-close to the equilibrium on $M_0$. The tangent space  of \(M_\varepsilon\) at this equilibrium contains the eigendirection corresponding to \(\lambda_+(\varepsilon)\). By uniqueness of the local unstable manifold, \(W^u(u_e,0,0)\) is contained locally in \(M_\varepsilon\), and this inclusion persists along the relevant portion of the orbit.
Denote by $(u_i, v^*, V^*)$ the point at which $W^u(u_e,0,0)$ crosses
$\{u = u_i\}$. This point depends smoothly on $(\sigma, \varepsilon)$.
We have 
\[
V^*(\sigma,\varepsilon)
\longrightarrow
\sigma\beta \mathcal{V}(\sigma)F(u_i^+)
\quad\text{as }\varepsilon\to0^+.
\]
In particular, since $\mathcal{V}(\sigma_0)=1$, we have 
$
V^*(\sigma_0,0)=\sigma_0\beta F(u_i^+)>0.
$

In the nonreactive region $\{u \le u_i\}$, $F \equiv 0$ and
system \eqref{eq:3d} reduces to
\begin{equation}\label{eq:linear-eps}
  u_\xi = u_e - u - \frac{1}{\beta}(v + \varepsilon V),
  \qquad
  v_\xi = V,
  \qquad
  \varepsilon V_\xi = -V.
\end{equation}
Observe that
$ (v + \varepsilon V)_\xi  = 0$,
so $v + \varepsilon V$ is constant throughout the nonreactive region,
equal to its value at the crossing, 
$
  v(\xi) + \varepsilon V(\xi) = v^* + \varepsilon V^*$,  $\xi \ge \xi_i$.
The third equation gives $V(\xi) = V^*e^{-(\xi-\xi_i)/\varepsilon}$,
and therefore
\[
  v(\xi) = v^* + \varepsilon V^*\!\left(1 - e^{-(\xi-\xi_i)/\varepsilon}\right).
\]
As $\xi \to +\infty$, $v(\xi) \to v^* + \varepsilon V^*$.
For the boundary condition $v(+\infty) = 1$ to hold, we must impose the
exact matching condition
\begin{equation}\label{eq:matching}
  v^* + \varepsilon V^* = 1.
\end{equation}
When \eqref{eq:matching} holds, the first equation of
\eqref{eq:linear-eps} becomes $u_\xi = u_e - u - \beta^{-1}= u_a - u$,
and the full nonreactive solution is given explicitly by
\begin{equation}\label{eq:nonreactive-sol}
  \begin{aligned}
  u(\xi) &= u_a + (u_i - u_a)\,e^{-(\xi-\xi_i)}, \\
  v(\xi) &= 1 - \varepsilon V^* e^{-(\xi-\xi_i)/\varepsilon}, \\
  V(\xi) &= V^* e^{-(\xi-\xi_i)/\varepsilon}.
  \end{aligned}
\end{equation}
These formulas confirm that $(u,v,V) \to (u_a, 1, 0) \in L$ as
$\xi \to +\infty$, satisfying the boundary conditions exactly.

We next explain  the mechanism for  the wave speed selection.
We define the separation function
\begin{equation}\label{eq:sep}
  S(\sigma, \varepsilon) = v^*(\sigma,\varepsilon) + \varepsilon
  V^*(\sigma,\varepsilon) - 1,
\end{equation}
where $v^*$ and $V^*$ are the coordinates of the crossing of
$W^u(u_e,0,0)$ with $\{u = u_i\}$. When $\varepsilon = 0$,
$S(\sigma, 0) = \mathcal{V}(\sigma) - 1$, so $S(\sigma_0, 0) = 0$ by
Lemma~\ref{lem:1}. Since the crossing data depend smoothly on
$(\sigma, \varepsilon)$, so does $S$. At $\varepsilon = 0$, due to \eqref{eq:monotone},
\[
  \frac{\partial S}{\partial \sigma}\bigg|_{(\sigma_0,\,0)}
  = \mathcal{V}'(\sigma_0) > 0.
\]
 The implicit function theorem therefore provides,
for $\varepsilon > 0$ sufficiently small, a unique smooth function
$\sigma(\varepsilon)$ with $\sigma(0) = \sigma_0$, such that
$S(\sigma(\varepsilon), \varepsilon) = 0$. The corresponding wave speed
is $c_\varepsilon = \sigma(\varepsilon)^{-1/2}$.

\begin{lemma}\label{lem:2}
Assume  that \eqref{cond} holds. There exists $\varepsilon_0>0$ such that for any  $0<\varepsilon \le \varepsilon_0$ there
exists a unique wave speed $c_\varepsilon > 0$ near $c_0$, with
$c_\varepsilon \to c_0$ as $\varepsilon \to 0$, such that system
\eqref{eq:7} with boundary conditions \eqref{eq:6} has a heteroclinic
orbit that asymptotically connects
$(u_e, 0)$ to $(u_a, 1)$, where  $u_e = u_a + \beta^{-1}$ is the burned temperature.
\end{lemma}

\subsection{The full system for small 
$\varepsilon$
 and
  $\delta$
 }


We now extend Lemma~\ref{lem:2} to the full traveling-wave system
\eqref{eq:5} with $\delta \ne 0$ small. After rescaling $\xi = cz$,
system \eqref{eq:5} can be written as the four-dimensional 
system of first-order equations, 
\begin{equation}\label{eq:4d}
  \begin{split}
  u_\xi &= U, \\
  U_\xi &= -U - c^{-2}vF(u) - \delta r c^{-2}vE(u), \\
  v_\xi &= V, \\
  \varepsilon V_\xi &= -V + \beta c^{-2}vF(u).
  \end{split}
\end{equation}
When $\delta = 0$, the conserved quantity \eqref{eq:cons-eps} defines
the three-dimensional linear set
\begin{equation*}\label{eq:C}
  \mathcal{C} = \left\{(u, U, v, V) : U + u + \beta^{-1}
  (\varepsilon V + v) = u_e\right\}
\end{equation*}
of the four-dimensional phase space.
The  restriction of \eqref{eq:4d}  to $\mathcal{C}$
is exactly system \eqref{eq:3d}, via the identification
$U = u_e - u - \beta^{-1}(v + \varepsilon V)$. The heteroclinic orbit
of \eqref{eq:3d} established in Lemma~\ref{lem:2} therefore corresponds
to a heteroclinic orbit of \eqref{eq:4d} with ${\delta=0}$ lying entirely
on $\mathcal{C}$, connecting $(u_e, 0, 0, 0)$ to $(u_a, 0, 1, 0)$.
We note that setting \(\varepsilon=0\) in the  restricted system  \eqref{eq:3d} recovers the reduced system \eqref{eq:15}.

The Jacobian of \eqref{eq:4d} with $\delta=0$ at $(u_e, 0, 0, 0)$ is
block upper-triangular. The eigenvalues  from $(u, U)$-block  are  $\lambda = 0$ and $\lambda = -1 < 0$. The eigenvalues from  $(v, V)$-block are  $$\lambda_{\pm} =\left(-1\pm\sqrt{1+4\varepsilon \beta c^{-2} F(u_e)}\right)/ (2\varepsilon), 
  $$   
    where
    $\lambda_+>0$ and $\lambda_-<0$.
Hence $(u_e, 0, 0, 0)$ has a one-dimensional unstable manifold
$W^u(u_e, 0, 0, 0)$. Since $\mathcal{C}$ is invariant at $\delta = 0$
and the heteroclinic orbit lies on $\mathcal{C}$, the strong unstable
eigenvector is tangent to $\mathcal{C}$, so
$W^u(u_e, 0, 0, 0) \subset \mathcal{C}$.

We treat \((u_e,c,\varepsilon,\delta)\) as  a joint set of parameters. At \(\varepsilon=0\), system \eqref{eq:4d} has a three-dimensional critical manifold
\[
\mathcal M_0=\left\{(u,U,v,V): V=\beta c^{-2}vF_+(u)\right\}.
\]
Introducing the fast variable \(s=\xi/\varepsilon\), we find that the normal eigenvalue of the corresponding fast system is \(-1\). Thus, \(\mathcal M_0\) is normally attracting. Since the reaction functions are discontinuous at \(u=u_i\), we extend the reactive expressions \(F_+\) and \(E_+\) smoothly across the ignition threshold. 

By the parameter-dependent version of Fenichel's theorem, the critical manifold persists, for sufficiently small \(\varepsilon\geq 0\) and \(|\delta|\), as a locally invariant slow manifold \(\mathcal M_{\varepsilon,\delta}\). We choose this manifold to contain the nearby burned equilibria. Locally, it can be represented as a graph
$
V=h(u,U,v;c,\varepsilon,\delta)$,
where
$
h(u,U,v;c,0,\delta)=\beta c^{-2}vF_+(u)$.

The flow restricted to  \(\mathcal M_{\varepsilon,\delta}\) is governed by a smooth three-dimensional vector field, depending jointly on  \((c,\varepsilon,\delta)\),  with smooth dependence on \(\varepsilon\) extending to \(\varepsilon=0\) from the right. 

At the burned equilibrium \((u_e,0,0)\), the linearization of the limiting restricted flow has eigenvalues \(0\), \(-1\), and \(\beta c^{-2}F_+(u_e)>0\). The zero eigenvalue corresponds to the family of burned equilibria, while the positive eigenvalue determines a one-dimensional strong unstable manifold. Since this eigenvalue is simple and separated from the remaining spectrum, the parameter-dependent unstable-manifold theorem implies that the strong unstable manifold depends smoothly on \((u_e,c,\varepsilon,\delta)\).

To determine the coordinates of the point  crossing the ignition, we follow the positive branch of this manifold from a small transverse section near the burned equilibrium to the section \(u=u_i\). At the front, this crossing is transverse because \(U^*=u_a-u_i<0\). Consequently, the crossing persists for nearby parameter values, and its coordinates
\[
(U^*,v^*,V^*)=(U^*,v^*,V^*)(u_e,c,\varepsilon,\delta)
\]
depend smoothly on all four parameters near \((u_a+\beta^{-1},c_0,0,0)\), with smoothness in \(\varepsilon\) understood from the right at \(\varepsilon=0\).

To achieve smoothnessy, we apply  parameter-dependent Fenichel theory  \cite{Fenichel1979, Jones1995}  for  positive integer \(k\) (the degree of smoothness),  on a compact portion of the reactive critical manifold containing the relevant orbit segment and extending past \(u=u_i\). Adding $c$, $\varepsilon$, $\delta$ to the fast system as variables with zero derivatives and applying Fenichel's theorem, we obtain the slow manifold as a graph $V = h(u, U, v; c, \varepsilon, \delta)$ with $h$  being  $C^k$-smooth up to $\varepsilon=0$.  For \(\varepsilon>0\), the  considered branch of  this graph is the unique strong unstable  manifold of the full reactive system at the chosen burned equilibrium. At \(\varepsilon=0\), the branch is determined by the reduced reactive flow. Thus the coordinates of the crossing points  obtained for $C^k$ extensions  of the considered  compact portion of the reactive
critical manifold for  different values of  \(k\) agree on overlaps. 

In the nonreactive region $\{u \le u_i\}$, $F \equiv 0$ and $E \equiv 0$,
so \eqref{eq:4d} reduces to the linear system
\begin{equation}\label{nonr}
  u_\xi = U, \quad U_\xi = -U, \quad v_\xi = V, \quad
  \varepsilon V_\xi = -V.
\end{equation}
Writing $\zeta = \xi - \xi_i \ge 0$, for \(\varepsilon>0\), the explicit solution  is
\begin{equation}\label{eq:nonreactive-4d}
  \begin{aligned}
  u(\zeta) &= u_i + U^*(1 - e^{-\zeta}), \\
  U(\zeta) &= U^* e^{-\zeta}, \\
  v(\zeta) &= v^* + \varepsilon V^*(1 - e^{-\zeta/\varepsilon}), \\
  V(\zeta) &= V^* e^{-\zeta/\varepsilon}.
  \end{aligned}
\end{equation}
As $\zeta \to +\infty$, $u \to u_i + U^*$ and $v \to v^* + \varepsilon V^*$.
The boundary condition $(u,v)(+\infty) = (u_a, 1)$ therefore require
both
\begin{equation}\label{eq:match1}
  U^* = u_a - u_i
\end{equation}
and
\begin{equation}\label{eq:match2}
  v^* + \varepsilon V^* = 1.
\end{equation}

For $\varepsilon=0$, system \eqref{nonr}  gives $V=0$ and $v_\xi=0$. Hence $v(\xi)\equiv v^*=1$ on the nonreactive side,
where the last equality follows from \eqref{eq:match2}  at $\varepsilon=0$.
The formulas for $u(\zeta)$ and $U(\zeta)$ in \eqref{eq:nonreactive-4d}  also hold in this limit.

We define two separation functions depending on
$(u_e, c, \varepsilon, \delta)$,
\begin{equation}\label{eq:sep-fns}
  \begin{aligned}
  G_1(u_e, c, \varepsilon, \delta) &= U^*(u_e, c, \varepsilon, \delta)
    - (u_a - u_i), \\
  G_2(u_e, c, \varepsilon, \delta) &= v^*(u_e, c, \varepsilon, \delta)
    + \varepsilon V^*(u_e, c, \varepsilon, \delta) - 1.
  \end{aligned}
\end{equation}
The traveling front exists when $G_1 = G_2 = 0$.

Next we discuss the selection of the wave speed and burned temperature.
At $(\varepsilon, \delta) = (0, 0)$, the conserved quantity \eqref{eq:9}
implies  $U^* + u_i + \beta^{-1}(v^* + \varepsilon V^*)= u_e$, so
\[G_1 = u_e - u_a - \beta^{-1} - 
\beta^{-1} G_2.\]
 Differentiating with
respect to $(u_e, c)$, we obtain
\[
  D_{(u_e,c)}(G_1, G_2)
  =
  \begin{pmatrix}
  1 - \beta^{-1}\partial_{u_e}G_2 &
  -\beta^{-1}\partial_c G_2 \\[4mm]
  \partial_{u_e}G_2 & \partial_c G_2
  \end{pmatrix},
\]
whose determinant is  $\partial_c G_2$. At
$(u_e, c, \varepsilon, \delta) = (u_a + \beta^{-1},\, c_0,\, 0,\, 0)$,
 function $G_2$ reduces to $\mathcal{V}(\sigma) - 1$ from
Section~2.2, so
\begin{equation*}\label{eq:jacobian}
  \det D_{(u_e,c)}(G_1,G_2)\big|_{(u_a+\beta^{-1},\,c_0,\,0,\,0)}
  = -\frac{2}{c_0^3}\,\mathcal{V}'(\sigma_0) \ne 0,
\end{equation*}
by \eqref{eq:monotone}. Since the crossing data depend smoothly on
all four parameters jointly, the implicit function theorem is applicable  at
$(u_a + \beta^{-1}, c_0, 0, 0)$, which implies that  smooth functions
$u_e(\varepsilon, \delta)$ and $c^*(\varepsilon, \delta)$ exist which are defined on
\(
  0 \le \varepsilon < \varepsilon_0\), \(|\delta| < \delta_0,
\)
with $\delta_0$ independent of $\varepsilon$, s such that 
$u_e(0, 0) = u_a + \beta^{-1}$, $c^*(0, 0) = c_0$, and $G_1 = G_2 = 0$.

To investigate  the dependence of the burned temperature on $\delta$, we define $$H = U + u + \beta^{-1}(v + \varepsilon V).$$ For $\delta \ne 0$,
equation \eqref{eq:4d} gives $H_\xi = -\delta r c^{-2}vE(u)$.
Integrating over the entire front and applying the boundary
conditions \eqref{eq:6}, we obtain
\begin{equation}\label{eq:ue-identity}
u_e(\varepsilon,\delta)
=u_a+\beta^{-1}
+\frac{\delta r}{c(\varepsilon,\delta)^2}
\int_{-\infty}^{+\infty}
v(\xi;\varepsilon,\delta)
E(u(\xi;\varepsilon,\delta))\,d\xi.
\end{equation}

Differentiating with respect to $\delta$ at $\delta=0$ gives
\[
\frac{\partial u_e}{\partial\delta}(\varepsilon,0)
=
\frac{r}{c_\varepsilon^2}
\int_{-\infty}^{+\infty}
v_\varepsilon(\xi)E(u_\varepsilon(\xi))\,d\xi
>0,
\]
where $(u_\varepsilon,v_\varepsilon)$ denotes the front
constructed in Lemma~\ref{lem:2}.

The integral is strictly positive since $v_\varepsilon>0$
and $E(u_\varepsilon)>0$ in the reactive region.
Consequently, the burned temperature is strictly
increasing with $\delta$ in a neighborhood of zero.
We, thus, obtained the following result about the existence of the heteroclinic orbit in \eqref{eq:5}. 
\begin{proposition}\label{lem:3}
Assume that \eqref{cond} holds. There exist $\varepsilon_0 > 0$ and $\delta_0 > 0$
and locally unique smooth functions
\(
  c^*(\varepsilon, \delta) > 0\) and 
  \(u_e(\varepsilon, \delta)\),
defined on a rectangle $[0, \varepsilon_0) \times (-\delta_0, \delta_0)$, with
$c^*(0,0) = c_0$ and $u_e(0,0) = u_a + \beta^{-1}$, such that for each
$(\varepsilon, \delta)$ in this rectangle, system \eqref{eq:5} with
boundary conditions \eqref{eq:6} has a heteroclinic orbit connecting
$(u_e(\varepsilon,\delta), 0)$ to $(u_a, 1)$ with wave speed
$c^*(\varepsilon, \delta)$. The burned temperature satisfies
\eqref{eq:ue-identity}, and in particular $u_e > u_a + \beta^{-1}$ for
$\delta > 0$ and $u_e < u_a + \beta^{-1}$ for $\delta < 0$.
\end{proposition}

Finally, we translate Proposition~\ref{lem:3} in the language of PDE solutions:
\begin{theorem}\label{thm:main}
Assume that \eqref{cond} holds, i.e., \(\beta(u_i-u_a)<1\). There exist \(\varepsilon_0>0\) and \(\delta_0>0\) and locally unique smooth functions \(c^*(\varepsilon,\delta)\) and \(u_e(\varepsilon,\delta)\), defined for \(0\le\varepsilon<\varepsilon_0\) and \(|\delta|<\delta_0\), such that for every \(\varepsilon>0\) and \(|\delta|<\delta_0\), the reaction-diffusion system  \eqref{eq:1} with \(q=1+\delta\) (equivalently, system \eqref{eq:4}) admits a traveling front solution $(u_f,v_f)$ connecting the burned state \((u_e,0)\) to the unburned state \((u_a,1)\).
The wave speed and burned temperature satisfy:
\begin{enumerate}
 \item[\rm (i)] At $\delta = 0$, $u_e(\varepsilon, 0) = u_a + \beta^{-1}$ for
  all $\varepsilon \in [0, \varepsilon_0)$, and $c^*(\varepsilon, 0)$
  reduces to the wave speed of Lemma~\ref{lem:2} for $\varepsilon > 0$
  and to $c_0$ of Lemma~\ref{lem:1} at $\varepsilon = 0$.
  \item[\rm (ii)] $c^*$ and $u_e$ depend smoothly on
    $(\varepsilon, \delta)$.
  \item[\rm (iii)]  The burned temperature satisfies
    \[
      u_e(\varepsilon,\delta) = u_a + \beta^{-1}
      + \frac{\delta r}{(c^*)^2}
      \int_{-\infty}^{+\infty} v_f(\xi)\,E(u_f(\xi))\,d\xi,
    \]
    and in particular $u_e > u_a + \beta^{-1}$ for $\delta > 0$, and
    $u_e < u_a + \beta^{-1}$ for $\delta < 0$ sufficiently small.
  \item[\rm (iv)] As $\varepsilon \to 0$, $c^*(\varepsilon, \delta) \to
    c^*(0, \delta)$ and $u_e(\varepsilon, \delta) \to u_e(0, \delta)$,
    and at $\delta = 0$ these limits recover $c_0$ and $u_a + \beta^{-1}$
    respectively.
\end{enumerate}
\end{theorem}

The traveling-wave profiles are continuously differentiable and piecewise twice continuously differentiable, satisfying the traveling-wave equations away from the ignition threshold and the corresponding matching conditions at \(u=u_i\).

\subsection{The competing reaction pathways}

The integral identity \eqref{eq:ue-identity} provides
an interpretation of the effect of competing reactions on the burned temperature. In the reactive region, the two reaction rates are
$
R_1(u,v)=ve^{-1/u}$, $
R_2(u,v)=rv e^{-f/u},
$
and their ratio is
$R_2/R_1=r e^{-(f-1)/u}$.
Thus, the parameters $r$ and $f$ determine the
relative importance of the two pathways, while
$\delta$ determines the difference in their heat releases.

Integrating the second equation
in \eqref{eq:5} over the front and applying
the boundary conditions  we obtain
$$
\int_{-\infty}^{+\infty}v_f(\xi)F(u_f(\xi))\,d\xi
=c^2 \beta^{-1}
$$
Consequently, \eqref{eq:ue-identity}
can be written as
\begin{equation}
\label{eq:pathway-fraction}
u_e-u_a=\beta^{-1}(1+\delta\Theta),
\,\, \mbox{ where }\,\, 
\Theta=\frac{r\displaystyle\int_{-\infty}^{+\infty}v_f(\xi)E(u_f(\xi))\,d\xi}{\displaystyle\int_{-\infty}^{+\infty}v_f(\xi)F(u_f(\xi))\,d\xi}
\end{equation}
Since $F(u)=e^{-1/u}+rE(u)$ in the reactive
region, we have $0<\Theta<1$.

The quantity $\Theta$ represents the fraction of
the total fuel consumption that occurs through the
second reaction pathway. Thus, the effect of unequal
heat releases on the burned temperature is weighted
by the relative contribution of this pathway.
In particular,
$
\frac{\partial u_e}{\partial\delta}(\varepsilon,0)
=\beta^{-1}\Theta(\varepsilon,0)>0.
$
Although $\Theta$ generally depends on the wave
profile and hence on the perturbation parameters,
the sign of the temperature change is determined
by $\delta$.

In the special case $r=f=1$, the two reaction
rates are identical, so $\Theta=1/2$ and
\eqref{eq:pathway-fraction} yields the
linear dependence of the burned temperature $u_e$
on $\delta$: 
\begin{equation}\label{ex}
u_e=u_a+(2+\delta)(/2\beta). \end{equation}
When $f\ne1$, the relative
contribution of the two pathways varies with
temperature, making their competition dependent
on the components of the  front.

\subsection{Numerical examples \label{num}}

\begin{figure}[p]
  \centering  \includegraphics[width=\textwidth]{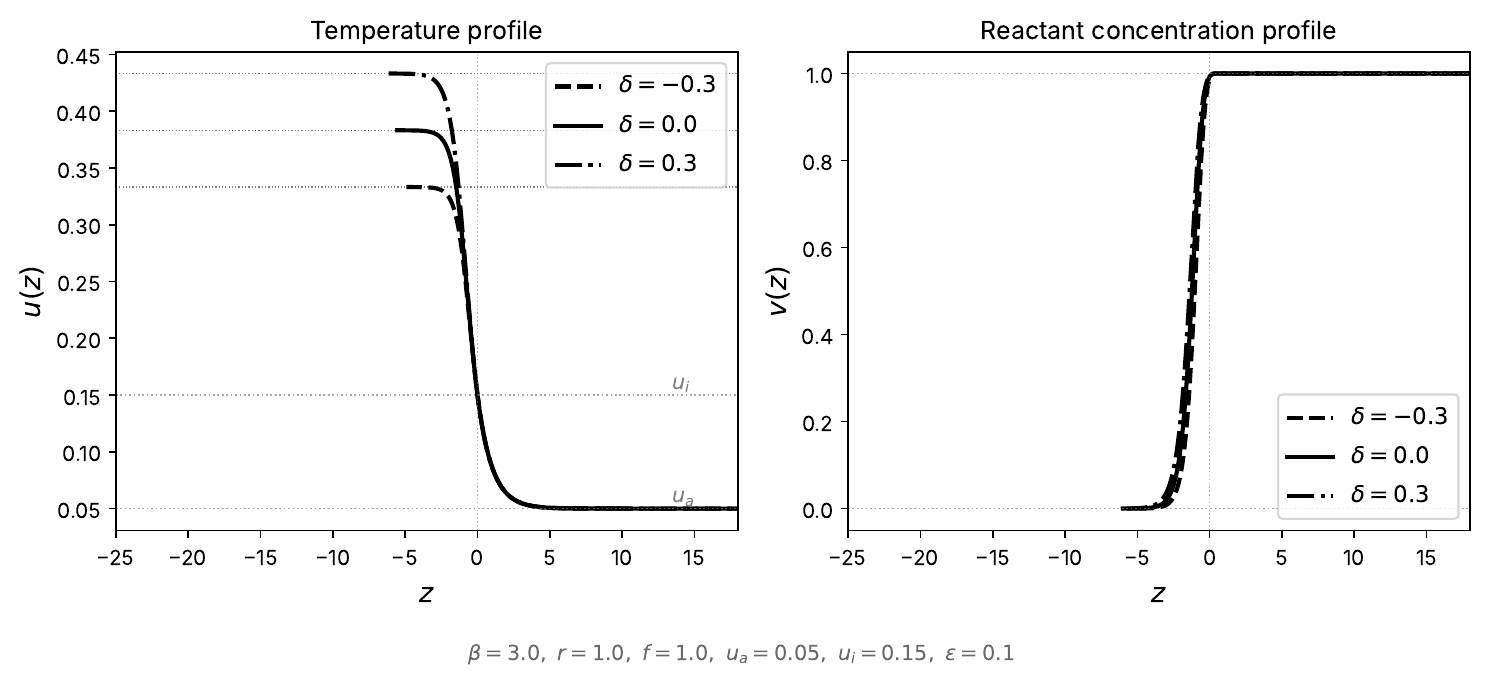}
  \caption{Traveling-wave profiles $(u(z), v(z))$ for the degenerate
case $r = f = 1$, with $\beta = 3$, $u_a = 0.05$, $u_i = 0.15$,
$\varepsilon = 0.1$, and $\delta \in \{-0.3, 0, 0.3\}$.
Left: temperature profile $u(z)$; the  dotted horizontal
lines mark the exact burned temperatures $u_e = u_a + (2+\delta)/(2\beta)$.
Right: reactant concentration $v(z)$.
The vertical dotted line marks the ignition-crossing location \(z=0\), where \(u(0)=u_i\).
Wave speeds are $c^* \approx 0.324$, $0.421$, $0.517$ respectively.
}
\label{fig:profiles_case1}
\end{figure}
\begin{figure}[p]
  \centering
  \includegraphics[width=\textwidth]{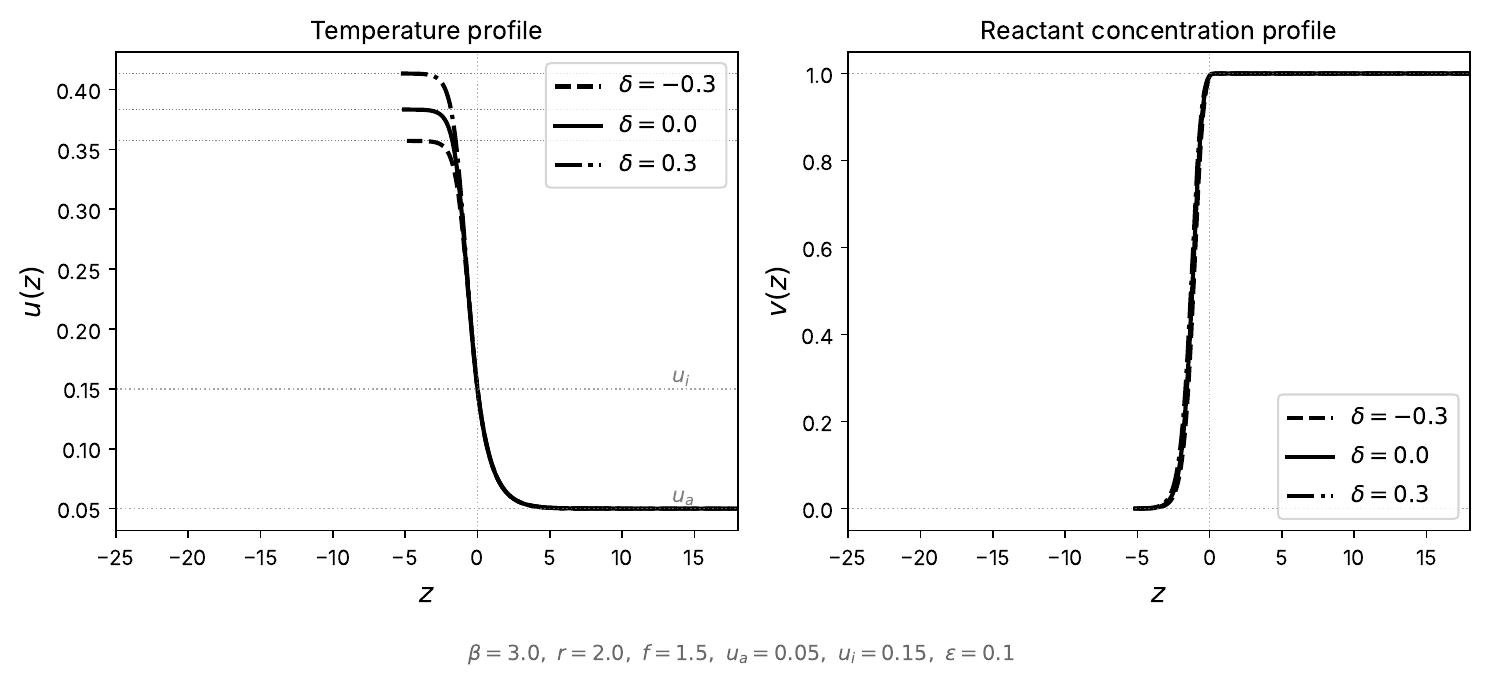}   \caption{Traveling-wave profiles $(u(z), v(z))$ for $r = 2$,
  $f = 1.5$, $\beta = 3$, $u_a = 0.05$, $u_i = 0.15$,   $\varepsilon = 0.1$, and $\delta \in \{-0.3, 0, 0.3\}$.   The dotted lines mark the computed burned temperatures
  $u_e \approx 0.357$, $0.383$, $0.413$, and the vertical dotted line marks the ignition-crossing location \(z=0\), where \(u(0)=u_i\). Wave speeds are
  $c^* \approx 0.302$, $0.344$, $0.393$ respectively.}
\label{fig:profiles_case2}
\end{figure}
 
Figures~\ref{fig:profiles_case1} and  ~\ref{fig:profiles_case2} illustrate traveling-wave profiles for two choices of the reaction parameters. We compute the fronts by shooting from the burned equilibrium to the ignition threshold and imposing the matching conditions \eqref{eq:match1}–\eqref{eq:match2}. The appendix gives the shooting initialization, solver settings, and refinement checks.

The numerical output can be partially verified against exact results in a special case. When $r = f = 1$, for  $u>u_i$, the reaction functions are $F(u) = 2e^{-1/u}$ and $E(u) = e^{-1/u}$,
so $\widetilde{F}(u) = (2+\delta)e^{-1/u}$. Multiplying the second
equation of \eqref{eq:5} by $(2+\delta)/(2\beta)$ and adding to the
first yields a conserved quantity, even for $\delta \ne 0$.
Applying the boundary conditions \eqref{eq:6} then gives the exact
burned temperature \eqref{ex}.
For the parameters $\beta = 3$, $u_a = 0.05$, $u_i = 0.15$,
$\varepsilon = 0.1$, this yields $u_e = 0.333$ for $\delta = -0.3$,
$u_e = 0.383$ for $\delta = 0$, and $u_e = 0.433$ for $\delta = 0.3$.
The burned temperatures in Figure~\ref{fig:profiles_case1}  are prescribed by this exact formula. 
Note that this special case is degenerate in the sense that $\delta$
enters only through the scalar factor $2 + \delta$, 
so the system reduces to a single-reaction combustion model with an effective heat-release parameter. In particular,
$u_e$ depends linearly on $\delta$ and the computed wave speeds increase across the three sampled values of \(\delta\).


Figure~\ref{fig:profiles_case2} illustrates
the generic case $r = 2$, $f = 1.5$, where $F(u) = e^{-1/u} +
2e^{-1.5/u}$ and $E(u) = e^{-1.5/u}$ in the reactive region.
Here no exact conserved quantity is available for $\delta \ne 0$,
the burned temperature and wave speed are determined jointly by the
matching conditions $G_1 = G_2 = 0$, and the dependence on $\delta$
is genuinely nonlinear. The separation between the three temperature
profiles is clearly visible, with $u_e$ and $c^*$ varying
notably with $\delta$.


To illustrate the singular limit in Theorem~\ref{thm:main}(iv), we fix \(\delta=0.3\) and use the remaining parameters from Figure~\ref{fig:profiles_case2}, with \(r=2\) and \(f=1.5\). In  Table~\ref{tab:epsilon-limit} we report the burned temperature \(u_e\) and wave speed \(c^*\) for decreasing \(\varepsilon\). The values at \(\varepsilon=0\) were computed directly from the reduced matching problem. As \(\varepsilon\) decreases, both quantities approach their reduced values, with the wave speed changing more noticeably than the burned temperature over the range shown.

\begin{table}[h]
\tbl{
Convergence   of $u_e$ and $c^*$  as $\varepsilon\to 0$, for $\delta=0.3$.}
{\begin{tabular}{ccc}
\toprule
$\varepsilon$ & $u_e$ & $c^*$ \\
\midrule
0.100 & 0.413415 & 0.393168 \\
0.050 & 0.413551 & 0.404319 \\
0.025 & 0.413631 & 0.410173 \\
0     & 0.413720 & 0.416215 \\
\hline
\end{tabular}}
\label{tab:epsilon-limit}
\end{table}

\section*{Disclosure statement}
The author declares no conflict of interest.

\section*{Funding}
The author was supported by the American Mathematical Society (AMS) and the Simons Foundation through the AMS-Simons Research Enhancement Grant for PUI Faculty. 

\section*{Declaration of AI use}


The author used Claude Opus 5.5 (Anthropic) to assist with writing the code for front profile calculation and with visualization of the outputs in  Figures 4 and 5 and with error evaluation in Appendix A. The author independently  verified the code. 
 Claude was also used  for initial Latex typesetting of handwritten formulas and  for  language  editing and language clarity improvement.  
The author takes full responsibility for the content of this work. 

\appendix
\section{Numerical computation of front profiles  }
\noindent {\bf Numerical method.}
The profiles in Figures~\ref{fig:profiles_case1}
and~\ref{fig:profiles_case2} are computed by shooting along the
one-dimensional unstable manifold of the burned equilibrium
$(u_e,0,0,0)$ in system~\eqref{eq:4d}. The initial condition is
placed at displacement $h=10^{-4}$ along eigenvector that corresponds to the positive eigenvalue of the linearization  at $(u_e,0,0,0)$, normalized by
$v_0=h$:
\[
  u_0 = u_e + u_{\rm c}\,h, \quad
  U_0 = \lambda_+ u_{\rm c}\,h, \quad
  v_0 = h, \quad
  V_0 = \lambda_+\,h,
\]
where $\lambda_+$ is the positive root of
$\varepsilon\lambda_+^2 + \lambda_+ - \frac{\beta}{c^2}F(u_e) = 0$
and
$
  u_{\rm c} = -\frac{F(u_e)+\delta r E(u_e)}{c^2\,\lambda_+(1+\lambda_+)}.
$
System \eqref{eq:4d} is integrated using \texttt{solve\_ivp}
(\texttt{RK45}, $\texttt{rtol}=10^{-9}$, $\texttt{atol}=10^{-11}$,
$\texttt{max\_step}=5\times10^{-3}$). Integration halts when $u$
first crosses $u_i$ from above. The wave speed is
selected by Brent's method applied to the separation function
\eqref{eq:sep}, $S(\sigma)=v^*+\varepsilon V^*-1=0$, with bracket
tolerance $\texttt{xtol}=10^{-14}$, so that termination is governed
by the ODE accuracy rather than the bracket width. The nonreactive
tail is appended using the exact solution \eqref{eq:nonreactive-4d};
no ODE integration is performed in the nonreactive region. For the
generic case (Figure~\ref{fig:profiles_case2}), where $u_e$ is also
unknown, a two-dimensional Newton solver is applied to the separation
functions \eqref{eq:sep-fns}, $(G_1,G_2)=0$.

\noindent {\bf Verification.}
The profiles in Figure~\ref{fig:profiles_case1} are computed from
the full system \eqref{eq:5} with $\varepsilon=0.1$.  
At \(\delta=0\), we compute \(c_\varepsilon\approx0.42066\) for the intermediate system \eqref{eq:7} with \(\varepsilon=0.1\), and \(c_0\approx0.44296\) for the reduced system \eqref{eq:8}.

For $r=f=1$, the boundary conditions \eqref{eq:6} determine $u_e$ exactly as $u_e=u_a+(2+\delta)/(2\beta)$,  independently of the
numerics. The numerical check is whether the computed orbit satisfies the matching condition \eqref{eq:matching},
$S(\sigma^*)=v^*+\varepsilon V^*-1=0$. The residuals with $h=10^{-4}$ are:
\[
\begin{array}{cccc}
\delta & c^* & u_e^{\rm exact} & |S(\sigma^*)| \\[4pt]
\hline\\[-8pt]
-0.3 & 0.324\,179\,237 & 0.333\,333\,\overline{3} & 1.3\times10^{-15}\\
\phantom{-}0 & 0.420\,664\,065 & 0.383\,333\,\overline{3} & 0 \\
\phantom{-}0.3 & 0.517\,227\,389 & 0.433\,333\,\overline{3} & 4.4\times10^{-16}
\end{array}
\]
The residuals are at floating-point unit roundoff, confirming that the matching condition \eqref{eq:matching} is satisfied to machine precision.

To separate the effect of the eigenvector initialization from the root-finding accuracy, we refine $h$ for all three values of $\delta$:
\[
\begin{array}{cccc}
h & c^*\ (\delta=-0.3) & c^*\ (\delta=0) & c^*\ (\delta=0.3) \\[4pt]
\hline\\[-8pt]
10^{-2} & 0.324\,180\,472 & 0.420\,665\,249 & 0.517\,228\,477 \\
10^{-3} & 0.324\,179\,242 & 0.420\,664\,069 & 0.517\,227\,391 \\
10^{-4} & 0.324\,179\,237 & 0.420\,664\,065 & 0.517\,227\,389 \\
10^{-5} & 0.324\,179\,238 & 0.420\,664\,065 & 0.517\,227\,388 \\
10^{-6} & 0.324\,179\,238 & 0.420\,664\,065 & 0.517\,227\,388
\end{array}
\]
The residual $|S(\sigma^*)|$ remains at roundoff for all $h$ and
all $\delta$. All three wave speeds agree to eight significant
figures for $h\leq10^{-4}$, confirming that the initialization
error is negligible at this displacement.

For the generic case $r=2$, $f=1.5$ (Figure~\ref{fig:profiles_case2}),
the two matching conditions \eqref{eq:sep-fns} are solved
simultaneously by a Newton iteration (\texttt{fsolve}) applied to
$(G_1,G_2)$, where $G_1 = U^*-(u_a-u_i)$ and $G_2 = v^*+\varepsilon
V^*-1$. The residuals at $h=10^{-4}$ are
\[
\begin{array}{ccccc}
\delta & c^* & u_e & |G_1| & |G_2| \\[4pt]
\hline\\[-8pt]
-0.3 & 0.302\,437\,970 & 0.357\,146\,87 & 1.4\times10^{-10} & 4.1\times10^{-10}\\
\phantom{-}0 & 0.344\,333\,378 & 0.383\,333\,33 & 7.2\times10^{-16} & 1.4\times10^{-15}\\
\phantom{-}0.3 & 0.393\,168\,493 & 0.413\,415\,21 & 4.2\times10^{-13} & 8.8\times10^{-13}
\end{array}
\]
At $\delta=0$ the residuals are at machine precision because
the Newton iteration reduces to the single-variable Brent step of
Section~\ref{S:23}. For \(\delta\ne0\), the residuals remain below \(5\times10^{-10}\), indicating that both matching conditions are satisfied to high numerical accuracy.


\begin{thebibliography}{99}

\bibitem{Balasuriya2007}
S.~Balasuriya, G.~Gottwald, J.~Hornibrook, and S.~Lafortune.
High Lewis number combustion wavefronts: a perturbative Melnikov analysis.
\textit{SIAM J.\ Appl.\ Math.} \textbf{67} (2007), 464--486.
\bibitem{Huang2018}
Z.~Huang, H.~S.~Sidhu, I.~N.~Towers, Z.~Jovanoski, and V.~V.~Gubernov.
Stability analysis of combustion waves for competitive exothermic reactions using Evans function.
\textit{Applied Mathematical Modelling} \textbf{54} (2018), 347--360.

\bibitem{Fenichel1979}
N.~Fenichel.
Geometric singular perturbation theory for ordinary differential equations.
\textit{J.\ Differential Equations} \textbf{31} (1979), 53--98.


\bibitem{GhazaryanJones2009} A. Ghazaryan and C. K. R. T. Jones. On the stability of high Lewis number combustion fronts.
Discrete and Continuous Dynamical Systems 24 (2009), 809-826.

\bibitem{GGJ} A. Ghazaryan, P.~Gordon, and C. K. R. T. Jones. Traveling waves in porous media combustion:
uniqueness of waves for small thermal diffusivity. Journal of Dynamics and Differential Equations, Vol. 19, No. 4, (2007), 951-966. 

 
\bibitem{GhazaryanJones2012} A. Ghazaryan and C. K. R. T. Jones. \emph{On the existence of high Lewis number combustion fronts},  J.
of Mathematics and Computers in Simulation:``On Nonlinear Waves: Computation and Theory,'' 82 (2012), 1133-1141. 

\bibitem{Ghazaryan2013} A.~Ghazaryan, J.~Humpherys,  and J.~Lytle. Spectral behavior of combustion fronts with high exothermicity,  \emph{SIAM J.~on Appl. Math.} \textbf{73} (2013), 422--437.

\bibitem{GLM} A.~R.~Ghazaryan, S.~Lafortune, V. Manukian.  \emph{Introduction to traveling waves.} Chapman and Hall/CRC, 2022.

\bibitem{Jones1995}
C.~K.~R.~T.~Jones.
Geometric singular perturbation theory,
in \textit{Dynamical Systems} (Montecatini Terme, 1994),
Lecture Notes in Math.\ \textbf{1609}, Springer, Berlin, 1995,  44--118.

\bibitem{HeatLoss}
A.~Ghazaryan, S.~Schecter, and P.~L.~Simon.
Gasless combustion fronts with heat loss.
\textit{SIAM J.\ Appl.\ Math.} \textbf{73} (2013), 1303--1326.

\bibitem{PMC}
A.~Ghazaryan, S.~Lafortune, and C.~Linhart.
Flame propagation in a porous medium. \textit{Physica D} \textbf{413} (2020), 132653.


\end{thebibliography}
\end{document}